\documentclass{lmcs}

\usepackage{amssymb}
\usepackage{booktabs}
\usepackage{needspace}
\usepackage{hyperref}

\theoremstyle{plain}
\newtheorem{maintheorem}[thm]{Main Theorem}

\newcommand{\vect}[1]{\mathbf{#1}}
\newcommand{\proofcase}[2]{\par\smallskip\noindent
  \textbf{Case~#1.}\enspace\emph{#2.}\enspace\ignorespaces}
\newcommand{\proofsubcase}[2]{\par\smallskip\noindent
  \hspace*{1em}\textbf{(#1)}\enspace\emph{#2.}\enspace\ignorespaces}
\newcommand{\proofpart}[1]{\par\smallskip\noindent
  \textbf{#1.}\enspace\ignorespaces}


\begin{document}

\title[Presburger Definability in Subtraction Games]{Presburger Definability of Losing Positions\texorpdfstring{\\}{ }in a Family of Two-Heap Subtraction Games}
\author[J.~Jin]{Jiaheng Jin\lmcsorcid{0009-0005-1629-4810}}
\address{School of Philosophy, Wuhan University, No.~299 Bayi Road,
  Wuhan 430072, Hubei Province, People's Republic of China}
\email{\href{mailto:jin_jiaheng@outlook.com}{\fontencoding{T1}\selectfont jin\_jiaheng@outlook.com}}

\begin{abstract}
For the two-heap subtraction game with moves $(1,2)$, $(3,4)$, and
$(4,6)$, Larsson, Saha, and Yokoo (2024) asked whether five coloring
rules generate exactly the losing positions in the middle region of
the board. We study a one-parameter generalization in which the moves
are $(1,2)$, $(n+1,2n)$, and $(n+2,2n+2)$, with $n$ a positive integer.
For each fixed $n$, we characterize the losing positions on the whole
board by a piecewise congruence criterion. By the theorem of Ginsburg
and Spanier (1966), the resulting Presburger definition of the losing
set is effectively equivalent to a semilinear representation. We give
the bases and generators explicitly. We also prove that no single
Presburger formula in $n$ and the two heap sizes defines the losing
positions for the entire family. For the original game ($n=2$), we
verify the coloring rules for all three regions in Figure~17 of
Larsson, Saha, and Yokoo, thus answering their question in the
affirmative.
\end{abstract}

\maketitle

\section{Introduction}\label{sec:introduction}

A position in a two-heap subtraction game is a pair $(x,y)\in\mathbb N^2$
of heap sizes, where $\mathbb N=\{0,1,2,\ldots\}$. The players take
turns choosing a move $(a,b)$ from a fixed set
$S\subseteq\mathbb N^2\setminus\{(0,0)\}$. The move removes $a$ counters
from the first heap and $b$ from the second, provided $a\leq x$ and
$b\leq y$. A player who cannot move loses. A \emph{losing position},
or $\mathcal P$-position, is one from which the second player can
force a win.

Backward induction on $x+y$ decides the outcome of any given
position. A description of the whole losing set lets us compare
games. For instance, given Presburger definitions of two losing
sets, we can decide whether the sets coincide by testing the formulas
for equivalence~\cite[Theorem~1.2]{gs}. In a broader class of games,
individual heaps may grow while the total decreases. For this class,
Larsson and W\"astlund~\cite[Theorem~1]{lw} proved that equality of
losing sets is undecidable given the number of heaps and two finite
move~sets.

How much information do we need to describe the losing set of a
subtraction game with finitely many moves? With one heap, an initial
segment and one period suffice, since the outcome sequence is
eventually periodic~\mbox{\cite[pp.~28--29]{ls}}. With two heaps,
Larsson, Saha, and Yokoo~\cite[Theorem~7]{lsy} proved eventual
periodicity along each row and column. The period and its starting
point may vary from one row or column to another. Can one still
give a finite description valid on the whole board?

For the game with moves $(1,2)$, $(3,4)$, and $(4,6)$,
\href{https://arxiv.org/pdf/2307.12458v4\#page=25}{Figure~17} of~\cite{lsy}
suggests such a description by coloring three regions of the board.
The lower and upper boundaries of the middle region $M$ have slopes
$4/3$ and $12/7$, respectively.
Section~\ref{sec:coloring} specifies their intercepts and assigns
boundary points to regions.

\Needspace{8\baselineskip}
The coloring of $M$ starts with two purple points, $(0,0)$ and $(0,1)$.
Each colored point $\vect p$ generates new points by the following five rules.
\begin{center}
\begin{tabular}{@{}lll@{}}
\toprule
Color of $\vect p$ & \multicolumn{2}{l@{}}{New point and its color}\\
\midrule
Purple & $\vect p+(2,4)$, green & $\vect p+(6,8)$, blue\\
Green  & $\vect p+(5,8)$, purple & $\vect p+(6,8)$, blue\\
Blue   & $\vect p+(6,8)$, blue &\\
\bottomrule
\end{tabular}
\end{center}

Let $C$ consist of the two initial points and all points obtained
from them by finitely many applications of the rules. Larsson, Saha,
and Yokoo~\cite[\S9]{lsy} ask whether $C$ is exactly the set of losing
positions in~$M$.

We answer this question by studying a family containing the game
of Figure~17. In Definition~48 of~\cite{lsy} the authors multiply all
moves by a common positive integer. We replace $2$ in
$(3,4)=2(1,2)+(1,0)$ by an integer $n\geq1$, keeping $(1,2)$ fixed
and taking the sum of the first two moves as the third. This gives
\[
  S_n=\{(1,2),(n+1,2n),(n+2,2n+2)\}.
\]
Write $P_n$ for the losing set. For $n=2$ we recover the game of Figure~17.

A single \emph{Presburger formula}, that is, a first-order formula
over $(\mathbb N,0,1,+,\leq)$, defines the legal move relation for
this family, since the move coordinates use only $n$, constants, and
addition. It is natural to ask two questions about the losing sets.
\begin{enumerate}[label=\textup{(\roman*)}]
\item Given $n$, can we compute a Presburger formula $\varphi_n(x,y)$
      defining $P_n$?
\item Can a single Presburger formula $\varphi(n,x,y)$ express
      $(x,y)\in P_n$ for all $n\geq1$?
\end{enumerate}
In (i), the formula may vary with $n$. In (ii), $n$ is a free variable
in a fixed formula.

Both questions can also be stated in terms of semilinear sets.
For $h\geq1$, a subset of $\mathbb N^h$ is \emph{linear} if it consists
of all points obtained from a fixed base point by adding nonnegative
integer combinations of finitely many fixed vectors in $\mathbb N^h$.
We call these vectors the \emph{generators} of the representation.
A finite union of linear sets is \emph{semilinear}. Ginsburg and
Spanier~\cite[Theorem~1.3]{gs} proved that a subset of $\mathbb N^h$
is Presburger-definable if and only if it is semilinear, and that one
can compute either description from the other.

We obtain the following three new results.

\begin{maintheorem}\label{thm:fixed-parameter}
For every $n\geq1$, the congruence criterion in
Theorem~\ref{thm:congruence-criterion} characterizes $P_n$ on the whole
board. From $n$ one can compute finitely many systems of linear
inequalities and congruences in $x,y$ such that $P_n$ is the union of
their solution sets. This gives a Presburger formula defining $P_n$.
One can also express $P_n$ effectively as a disjoint union of
finitely many linear sets.
Within each linear set the coefficients of the generators are unique.
\end{maintheorem}

\begin{maintheorem}\label{thm:nonuniform}
No Presburger formula $\varphi(n,x,y)$ defines the set
\[
  \{(n,x,y)\in\mathbb N^3\mid n\geq1 \text{ and } (x,y)\in P_n\}.
\]
\end{maintheorem}

\begin{maintheorem}\label{thm:figure17}
With the boundaries specified in Section~\ref{sec:coloring}, the
coloring rules for each region $R$ of Figure~17 generate exactly $P_2\cap R$. In particular, $P_2\cap M=C$.
\end{maintheorem}

This answers the question of Larsson, Saha, and Yokoo in the affirmative.\footnote{In a
\href{https://github.com/1337isnot1337/solved-conjectures/issues/997}{GitHub
post} (27 November 2026, \S7), NHLOCAL reports a formula for the
Grundy values of this game and of the games obtained by multiplying
all three moves by the same positive integer. If correct, the description
of the positions of Grundy value zero in $M$ would give an independent
answer to the same question. The two works differ in
both method and main results.}

\Needspace{6\baselineskip}
Section~\ref{sec:criterion} derives the congruence criterion by
tracking losing blocks on successive diagonals.
Section~\ref{sec:definability} answers the two definability questions
and then gives the explicit semilinear representation of $P_n$.
In Section~\ref{sec:coloring} we use its generators to verify the
coloring rules for $n=2$. Section~\ref{sec:conclusion} asks whether
the losing set is Presburger-definable for every two-heap game with
three subtraction moves.

\section{A congruence criterion for losing positions}\label{sec:criterion}

We derive the congruence criterion of Main Theorem~\ref{thm:fixed-parameter}
in two stages. We first compress the board by replacing $y$ with
$\lfloor y/2\rfloor$. We then determine the losing positions along
the diagonals of the compressed board and read off the criterion
(Theorem~\ref{thm:congruence-criterion}).

\subsection{Losing positions and diagonal coordinates}\label{subsec:diagonal-coordinates}

Fix $n\geq1$. Every move in $S_n$ decreases the first heap, so a play
from $(x,y)$ lasts at most $x$ moves. An \emph{option} is a position
reachable in one legal move. A position is winning if and only if
it has a losing option. It is losing if and only if all its options
are winning~\cite[Theorem~2.15]{anw}. This includes positions with
no options.

We use these rules to test a proposed losing set. We state the test
for any finite number of heaps, since we shall also use it for one
heap.

\begin{lem}[Criterion for the losing set]\label{lem:losing-set-criterion}
Consider a normal-play subtraction game on \mbox{$h\geq1$} heaps. Each move specifies how
many counters to remove from each heap and removes at least one
counter in total. Let $S\subseteq\mathbb N^h\setminus\{\vect 0\}$
be the finite set of allowed moves. For $A\subseteq\mathbb N^h$,
write $A+S=\{\vect a+\vect s\mid \vect a\in A,\ \vect s\in S\}$.
Then $A$ is the set of all losing positions if and only if
\[
 \mathbb N^h\setminus A=A+S.
\]
Equivalently, no move from a position in $A$ leads back into $A$, and
every position outside $A$ has at least one move into $A$.
\end{lem}
\begin{proof}
A position $\vect z$ has an option in $A$ precisely when
$\vect z=\vect a+\vect s$ for some $\vect a\in A$ and $\vect s\in S$.
If $A$ is the losing set, the positions with such an option are exactly
the winning positions. This gives $\mathbb N^h\setminus A=A+S$.

Conversely, assume the equality. We prove by induction on the total
number of counters that $\vect z$ is losing exactly when $\vect z\in A$.
Each option has a smaller total.

\proofcase{1}{$\vect z\in A$}
The equality gives $\vect z\notin A+S$. Every option lies outside $A$
and hence is winning by induction. Thus, $\vect z$ is losing, including
when it has no options.

\proofcase{2}{$\vect z\notin A$}
Now $\vect z\in A+S$, so some option lies in $A$. This option is
losing by induction, and hence $\vect z$ is winning.
\end{proof}

\Needspace{8\baselineskip}
For $S_n$ we can simplify the board before applying this test.
Each move removes an even number of counters from the second heap.
Hence, if $y=2k+\epsilon$ with $k=\lfloor y/2\rfloor$ and
$\epsilon\in\{0,1\}$, the remainder $\epsilon$ never changes.

\begin{lem}\label{lem:paired-heights}
For $x,k\in\mathbb N$ and $\epsilon\in\{0,1\}$, the position
$(x,2k+\epsilon)$ in the game with move set $S_n$ has the
same outcome as $(x,k)$ in the game with move set
\[
 T_n=\{(1,1),(n+1,n),(n+2,n+1)\}.
\]
\end{lem}
\begin{proof}
A move $(a,2b)\in S_n$ is legal at $(x,2k+\epsilon)$ exactly when
$a\leq x$ and $b\leq k$, since $2b\leq2k+\epsilon$ is equivalent to
$b\leq k$. Its destination $(x-a,2(k-b)+\epsilon)$ corresponds to
$(x-a,k-b)$. As $(a,2b)$ runs through $S_n$, the pair $(a,b)$ runs
through $T_n$. Thus, for fixed $\epsilon$, the bijection
$(x,2k+\epsilon)\mapsto(x,k)$ preserves options in both directions
and carries winning strategies from either game to the other.
\end{proof}

Write $\widehat P_n$ for the set of losing positions in the compressed
game with move set $T_n$. The lemma gives
\[
 (x,2k)\in P_n\quad\Longleftrightarrow\quad (x,k)\in\widehat P_n
 \quad\Longleftrightarrow\quad (x,2k+1)\in P_n .
\]

On the compressed board the coordinates of each move in $T_n$
differ by at most one. This suggests labeling the diagonals by
$d=x-k$. Subtracting $(a,b)$ changes this index to $(x-a)-(k-b)=d-(a-b)$.
Thus, $(1,1)$ stays on diagonal $d$, and the other two moves go to
diagonal $d-1$. On diagonal $d$ the point with index $k$ is $(k+d,k)$.
Both heap sizes are nonnegative exactly when $k\geq\max\{0,-d\}$.
In coordinates $(d,k)$ the candidate options are
\begin{equation}\label{eq:diagonal-options}
 \begin{array}{ll}
 \text{on diagonal }d &(d,k-1),\\
 \text{on diagonal }d-1 &(d-1,k-n),\ (d-1,k-n-1).
 \end{array}
\end{equation}
A pair $(d',k')$ in this list is legal exactly when
$k'\geq0$ and $d'+k'\geq0$.

Write $L_d$ for the set of indices $k$ of losing positions on diagonal
$d$ of the compressed board. Thus,
\[
 L_d=\{k\in\mathbb N\mid k+d\geq0\text{ and }(k+d,k)\in\widehat P_n\}.
\]
By~\eqref{eq:diagonal-options}, once $L_{d-1}$ is known, we can
determine the outcomes on diagonal $d$ in increasing order of $k$.
The only possible move on the same diagonal leads to index $k-1$.
Since $d$ runs through all integers, there is no first diagonal at
which to start this recursion. We determine $L_d$ for all $d\leq0$
at once and then proceed by induction from diagonal $0$.

\subsection{Periodicity on the diagonals \texorpdfstring{$d\leq0$}{d <= 0}}\label{subsec:periodicity}

For $d\leq0$ we have $x\leq k$. In this region the first heap alone
determines which moves are legal. This gives a common period for the outcomes on these diagonals.

All intervals below are intervals of integers. For a set $A$ of
integers and an integer $s$, write $A+s=s+A=\{a+s\mid a\in A\}$ and
$A-s=A+(-s)$. For $u\in\mathbb N$, let
$E_u=\{r\in\mathbb N\mid r\leq u,\ 2\mid r\}$ be the set of nonnegative
even integers at most $u$. We have $|E_n|=\lfloor n/2\rfloor+1$. Put
\[
 t_n=n+1+2|E_n|=
 \begin{cases}
  2n+2 & \text{if $n$ is odd},\\
  2n+3 & \text{if $n$ is even}.
 \end{cases}
\]
For an integer $u$ and a positive integer $\mu$, write $u\bmod\mu$
for the remainder $r$ on division by $\mu$, with $0\leq r<\mu$.

\Needspace{8\baselineskip}
\begin{lem}\label{lem:nonpositive-diagonals}
Let $d\leq0$. A position $(x,k)$ on diagonal $d$ is losing if and
only if $x\bmod t_n\in E_n$. Equivalently,
\[
 L_0=\bigcup_{i\geq0}(i t_n+E_n),\qquad L_d=L_0-d.
\]
\end{lem}
\begin{proof}
Each $(a,b)\in T_n$ satisfies $b\leq a$. If $a\leq x$, then
$b\leq a\leq x\leq k$, so the move is legal. The new diagonal has
index $d-(a-b)\leq0$. Thus, throughout play, $(a,b)$ is legal
exactly when the first heap contains at least $a$ counters. The
game reduces to a one-heap game with permitted subtractions
$1,n+1,n+2$.

To apply Lemma~\ref{lem:losing-set-criterion} to this one-heap
game, we first verify the required equality on a single period,
\[
 E_n+\{1,n+1,n+2\}=[0,t_n-1]\setminus E_n.
\]
For each allowed subtraction $s$, the heap sizes from which
subtracting $s$ leaves a member of $E_n$ are precisely the numbers
$r+s$ with $r\in E_n$. These form the translate $E_n+s$.

\proofcase{1}{$0\leq x\leq n$}
No move is possible from a heap of size $0$. For $1\leq x\leq n$
the only legal subtraction is $1$, and $x-1\in E_n$ exactly when
$x$ is odd. Thus, the intersection
of the left-hand side with $[0,n]$ is $[0,n]\setminus E_n$.

\proofcase{2}{$n+1\leq x<t_n$}
For $r\in E_n$, the starting sizes for the two larger subtractions
form the pair $\{n+1+r,n+2+r\}$.
The first pair is $\{n+1,n+2\}$. Successive values of $r$ differ by
two, so each pair begins immediately after the preceding pair ends.
The $|E_n|$ pairs cover $2|E_n|$ consecutive sizes, the last of
which is $n+2|E_n|=t_n-1$. Hence,
\[
 (E_n+(n+1))\cup(E_n+(n+2))=[n+1,t_n-1].
\]
Since $E_n+1\subseteq[1,n+1]$, none of the three translates extends
beyond $t_n-1$. This proves the claimed equality.

Translating both sides by $i t_n$ gives, for each $i\geq0$,
\[
 (i t_n+E_n)+\{1,n+1,n+2\}
 =[i t_n,(i+1)t_n-1]\setminus(i t_n+E_n).
\]
The periods $[i t_n,(i+1)t_n-1]$ partition $\mathbb N$. Taking the union
over $i\geq0$ and writing $A=\bigcup_{i\geq0}(i t_n+E_n)$, we obtain
\[
 A+\{1,n+1,n+2\}=\mathbb N\setminus A.
\]
By Lemma~\ref{lem:losing-set-criterion}, a heap of size $x$ is losing
if and only if $x\in A$, or equivalently $x\bmod t_n\in E_n$.
On diagonal $0$ we have $k=x$, so $L_0=A$. On any diagonal $d\leq0$,
a position with $x$ counters in the first heap has index $k=x-d$.
Thus, $L_d=L_0-d$.
\end{proof}

The one-heap result also follows from the sequences of Grundy values
computed by Ho~\cite[Theorem~4 and Table~1]{ho}. For odd $n$, see
also Berlekamp, Conway, and Guy~\cite[p.~530]{bcg3}.

\subsection{Gaps, excluded intervals, and losing blocks}\label{subsec:gaps}

We now use diagonal $0$ as the starting point for the recursion.
For $d\geq0$ the indices on diagonal $d$ run through $\mathbb N$.
By~\eqref{eq:diagonal-options}, each losing index $j$ on this
diagonal gives two winning indices $j+n,j+n+1$ on diagonal $d+1$.
Both have a move to $j$. We use these pairs to partition the next
diagonal into intervals. Lemma~\ref{lem:recursive-construction}
justifies the construction, and Lemma~\ref{lem:gap-outcomes}
determines the outcomes in each~interval.

\smallskip
\noindent\emph{The intervals on diagonal $0$.}
For each $i\geq0$, split the $i$th period into two integer intervals.
Call the first its \emph{gap} and the second its \emph{excluded interval}.
They are, respectively,
\[
 G_{0,i}=[i t_n,i t_n+n],\qquad
 I_{0,i}=[i t_n+n+1,(i+1)t_n-1].
\]
Here $x=k$. By Lemma~\ref{lem:nonpositive-diagonals}, the losing
indices in this period are $i t_n+E_n$. They occur at every other
index of the gap, starting at its left endpoint.

\smallskip
\noindent\emph{The losing block in a gap.}
On each diagonal $d\geq0$ we number the gaps from left to right,
starting at $i=0$. Write $G_{d,i}$ for gap $i$ and $I_{d,i}$ for
the excluded interval immediately after it. Given a nonempty gap
$G_{d,i}=[\ell,u]$, define its \emph{losing block} by
\[
 B_{d,i}=\{k\in G_{d,i}\;\mid\;2\mid(k-\ell)\}=\ell+E_{u-\ell}.
\]
Thus, we select $\ell,\ell+2,\ldots$ up to the last such index in
the gap. The intervening indices also belong to the gap. On diagonal
$0$ this gives $B_{0,i}=i t_n+E_n$. Lemma~\ref{lem:gap-outcomes}
justifies the same selection on later diagonals.

\smallskip
\noindent\emph{Passage to the next diagonal.}
Given the blocks on diagonal $d$, first form the excluded intervals
on diagonal $d+1$ by setting
\[
 I_{d+1,i}=(B_{d,i}+n)\cup\bigl(B_{d,i}+(n+1)\bigr)
 \qquad(i\geq0).
\]
Take the first gap before $I_{d+1,0}$ and each subsequent gap
between two successive excluded intervals. Explicitly,
\[
 \begin{aligned}
 G_{d+1,0}&=[0,\min I_{d+1,0}-1],\\
 G_{d+1,i+1}&=[\max I_{d+1,i}+1,\ \min I_{d+1,i+1}-1]
                       &&(i\geq0).
 \end{aligned}
\]
Select every other index in each new gap, starting at its left
endpoint, to form the blocks on diagonal $d+1$.

\begin{figure}[!htbp]
\centering
\begin{tikzpicture}[x=1.085pt,y=1pt,font=\footnotesize,inner sep=0pt,
 gap/.style={fill=jade!8,draw=jade!83,line width=.46pt},
 excl/.style={fill=ochre!11,draw=ochre!83,line width=.46pt},
 hit/.style={circle,draw=jade!90!black,fill=jade,minimum size=4.7pt,line width=.45pt},
 skipindex/.style={circle,draw=jade!90!black,fill=white,minimum size=4.7pt,line width=.62pt},
 first/.style={->,>=stealth,draw=jade!83!black,line width=.78pt},
 second/.style={->,>=stealth,draw=ochre,line width=.78pt,dash pattern=on 3pt off 1.65pt}]
\definecolor{jade}{RGB}{16,97,100}
\definecolor{ochre}{RGB}{160,76,26}
\foreach \y in {0,71}{
 \foreach \a/\b/\c in {0/51/105,125/180/233,233/280/327}{
  \draw[gap] (\a,\y) rectangle (\b,\y+25);
  \draw[excl] (\b,\y) rectangle (\c,\y+25);
 }
 \foreach \x in {115,337}{\node at (\x,\y+12.5) {$\cdots$};}
}
\node[anchor=east] at (-5,83.5) {$d$};
\node[anchor=east] at (-5,12.5) {$d+1$};
\foreach \a/\b/\j in {25.5/78/0,152.5/206.5/i,256.5/303.5/{i+1}}{
 \node at (\a,106) {$G_{d,\j}$};
 \node at (\b,106) {$I_{d,\j}$};
 \node at (\a,-10) {$G_{d+1,\j}$};
 \node at (\b,-10) {$I_{d+1,\j}$};
}
\node at (8,89) {$0$};
\node at (133,89) {$j$};
\node at (156,89) {$j+2$};
\foreach \x in {8,133,156,241}{\node[hit] at (\x,78) {};}
\node[skipindex] at (144.5,78) {};
\foreach \x in {32,172,264}{\node at (\x,78) {$\cdots$};}
\foreach \x in {51,180,280}{
  \foreach \u in {8,18}{\draw[ochre!76!black,line width=.88pt] (\x+\u,80.3)--(\x+\u,86.7);}
  \node at (\x+35,83.5) {$\cdots$};
}
\foreach \a/\b/\c in {8/59/79,133/185.5/196,156/206.5/217,241/287/300}{
 \draw[first] (\a+1,74.8) -- (\b-1,22.6);
 \draw[second] (\a+3.5,76) -- (\c-1,22.6);
 \foreach \x in {\b,\c}{\draw[ochre!76!black,line width=.88pt] (\x,14.6)--(\x,21);}
}
\node at (25.5,12.5) {$[0,n-1]$};
\node at (59,7.4) {$n$};
\node at (79,7.4) {$n+1$};
\foreach \x in {97,226.5,317}{\node at (\x,17.5) {$\cdots$};}
\foreach \x in {133,241}{\node[hit] at (\x,12.5) {};}
\foreach \x in {157,264}{\node at (\x,12.5) {$\cdots$};}
\node[hit] at (8,-32) {};
\node[anchor=west] at (14,-32) {block member};
\node[skipindex] at (100,-32) {};
\node[anchor=west] at (106,-32) {other gap index};
\draw[first] (211,-32)--(230,-32);
\node[anchor=west] at (234,-32) {$+n$};
\draw[second] (268,-32)--(287,-32);
\node[anchor=west] at (291,-32) {$+(n+1)$};
\end{tikzpicture}
\caption{Two successive diagonals aligned by gap number.
The first gap is $[0,n]$ on diagonal $0$. On every later diagonal
it is $[0,n-1]$, since $0$ gives the pair $n,n+1$.
When $j,j+2\in B_{d,i}$, the two pairs of arrows end at four consecutive
indices in $I_{d+1,i}$. The intervals are drawn schematically.}\label{fig:gap-transfer}
\end{figure}
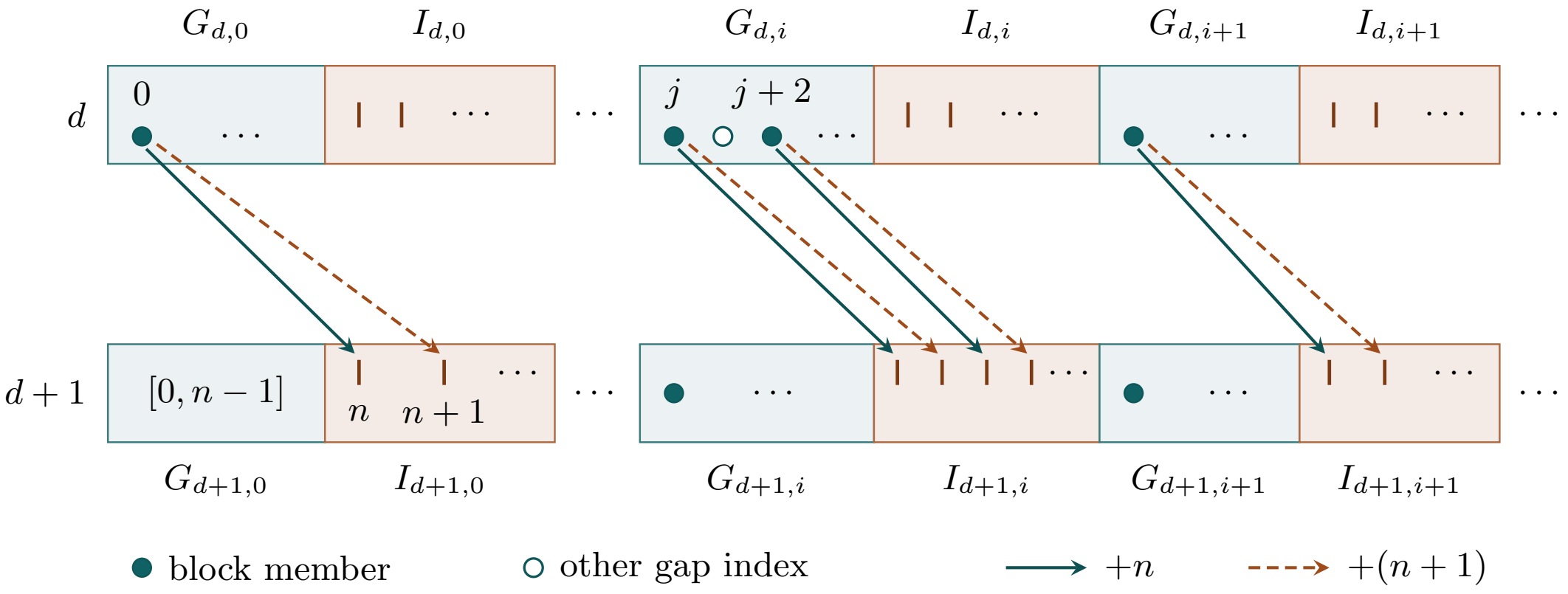

Figure~\ref{fig:gap-transfer} shows the construction at the left
boundary and at two successive gaps farther to the right. The arrows
give the two translations, so the corresponding moves go in the
opposite direction.

To leave room for a gap between consecutive excluded intervals on
diagonal $d+1$, we shall use the bound $|I_{d,i}|\geq2$ on diagonal $d$.

\Needspace{8\baselineskip}
\begin{lem}[Recursive construction]\label{lem:recursive-construction}
For each $d\geq0$ the construction is well defined and has the following properties.
\begin{enumerate}[label=\textup{(\roman*)}]
\item The gaps and excluded intervals are finite nonempty integer intervals.
\item They partition $\mathbb N$ in the order
$G_{d,0}, I_{d,0}, G_{d,1}, I_{d,1},\ldots\,$.
\item Each $I_{d,i}$ contains at least two indices.
\end{enumerate}
\end{lem}
\begin{proof}
We prove \textup{(i)}--\textup{(iii)} together by induction on $d$.

\proofpart{Base case, $d=0$}
For each $i\geq0$, the two intervals have sizes
\[
 |G_{0,i}|=n+1,\qquad |I_{0,i}|=t_n-(n+1)=2|E_n|\geq2.
\]
This gives \textup{(i)} and \textup{(iii)}.

Each pair consists of two
consecutive intervals with union \mbox{$[i t_n,(i+1)t_n-1]$}.
These periods partition $\mathbb N$ in order, proving \textup{(ii)}.

\proofpart{Induction step}
Assume \textup{(i)}--\textup{(iii)} for $d$. We verify them for $d+1$.

\proofpart{Step 1. Excluded intervals}
By \textup{(i)}, the gap $G_{d,i}$ is finite and nonempty.
Its block contains $\min G_{d,i}$.
Each $j\in B_{d,i}$ gives the pair \mbox{$\{j+n,j+n+1\}$}.
The next member of the block, if any, is $j+2$, so the next pair
starts at $j+n+2$. The pairs therefore fill the interval
\[
 I_{d+1,i}=[\min B_{d,i}+n,\ \max B_{d,i}+n+1].
\]
Its size is $\max B_{d,i}-\min B_{d,i}+2\geq2$, even for a singleton
block. This proves \textup{(iii)} and the assertion about excluded
intervals in \textup{(i)}.

\proofpart{Step 2. Gaps}
We show that each gap is nonempty.

\proofsubcase{a}{The first gap}
By \textup{(ii)}, $G_{d,0}$ starts at $0$, so $\min B_{d,0}=0$.
Thus, $\min I_{d+1,0}=n$, and $G_{d+1,0}=[0,n-1]$ is nonempty
because $n\geq1$.

\proofsubcase{b}{The remaining gaps}
By \textup{(ii)}, $G_{d,i},I_{d,i},G_{d,i+1}$ are consecutive.
Each block lies in its gap and contains its left endpoint. Hence,
\[
 \max B_{d,i}\leq\min I_{d,i}-1,\qquad
 \min B_{d,i+1}=\max I_{d,i}+1.
\]
Using Step~1 and then \textup{(iii)} on diagonal $d$, we obtain
\[
 \begin{aligned}
 \min I_{d+1,i+1}-\max I_{d+1,i}
 &=(\min B_{d,i+1}+n)-(\max B_{d,i}+n+1)\\
 &=\min B_{d,i+1}-\max B_{d,i}-1\\
 &\geq(\max I_{d,i}+1)-(\min I_{d,i}-1)-1\\
 &=\max I_{d,i}-\min I_{d,i}+1\\
 &=|I_{d,i}|\geq2.
 \end{aligned}
\]
Thus, the finite gap $G_{d+1,i+1}$ contains at least one index,
proving \textup{(i)} for $d+1$.

\proofpart{Step 3. The partition}
The intervals start at $0$ and each begins just after the previous one ends. Thus, they are pairwise disjoint and, for every $j\geq0$,
\[
 \bigcup_{i=0}^{j}\bigl(G_{d+1,i}\cup I_{d+1,i}\bigr)
       =[0,\max I_{d+1,j}].
\]
The right endpoints $\max I_{d+1,j}$ increase strictly with $j$.
For each $k\in\mathbb N$, some endpoint is therefore at least $k$,
so the intervals cover $\mathbb N$. This proves \textup{(ii)} for
$d+1$ and completes the~induction.
\end{proof}

The partition is now established. To relate it to the moves of the
game, collect the excluded intervals and the blocks on each diagonal
$d\geq0$ into the two sets
\[
 I_d=\bigcup_{i\geq0} I_{d,i},\qquad B_d=\bigcup_{i\geq0} B_{d,i}.
\]
Taking the union over $i$ in the definition of $I_{d+1,i}$ gives
\begin{equation}\label{eq:diagonal-transfer}
 I_{d+1}=(B_d+n)\cup\bigl(B_d+(n+1)\bigr).
\end{equation}
These two shifts reverse the moves from diagonal $d+1$ to
diagonal $d$ in~\eqref{eq:diagonal-options}. This observation lets
us identify the selected indices with the losing indices.

\Needspace{8\baselineskip}
\begin{lem}\label{lem:gap-outcomes}
On each diagonal $d\geq0$, every position with index in $I_d$ is winning.
In each gap the outcomes alternate, starting with a loss at its left
endpoint. Thus, the losing indices in $G_{d,i}$ are exactly $B_{d,i}$,
and $L_d=B_d$.
\end{lem}
\begin{proof}
We induct on $d$. On diagonal $0$ the formula
$B_{0,i}=i t_n+E_n$ and Lemma~\ref{lem:nonpositive-diagonals} give
$L_0=B_0$. Thus, every position with index in $I_0$ is winning. Within each
gap the outcomes alternate, beginning with a loss at its left endpoint.

Suppose $d\geq1$ and $L_{d-1}=B_{d-1}$. By~\eqref{eq:diagonal-options}
a position of index $k$ has a losing option on diagonal $d-1$ exactly
when $k-n$ or $k-n-1$ belongs to $B_{d-1}$. By~\eqref{eq:diagonal-transfer}
this is equivalent to $k\in I_d$.

\proofcase{1}{$k$ lies in an excluded interval}
Here $k\in I_d$, so the player to move can reach a losing position
on diagonal $d-1$. The position of index $k$ is winning.

\proofcase{2}{$k$ lies in a gap $G_{d,i}$}
From any index in this gap, every option on diagonal $d-1$ is winning. At the left endpoint
$\ell=\min G_{d,i}$, the options on diagonal $d$ are
\[
 \begin{cases}
 \text{none},&\ell=0,\\
 \ell-1\text{ in the preceding excluded interval},&\ell>0.
 \end{cases}
\]
If $\ell>0$, the option $\ell-1$ is winning by Case~1.
Thus, all options from $\ell$ are winning, so $\ell$ is losing. At every later index $k$ in this gap, the only option on the
same diagonal is $k-1$. Hence, $k$ is losing exactly when $k-1$ is
winning. The losing indices in the gap are therefore precisely the members of $B_{d,i}$.

By Lemma~\ref{lem:recursive-construction}\textup{(ii)}, the two
cases cover all indices. Hence, $L_d=B_d$, completing the~induction.
\end{proof}

For instance, when $n=2$, the blocks $\{0,2\}$ and $\{7,9\}$ on
diagonal $0$ give the excluded intervals $[2,5]$ and $[9,12]$
on diagonal $1$. The gap $[6,8]$ between them contains the
losing block $\{6,8\}$.

\subsection{From losing blocks to the congruence criterion}\label{subsec:blocks}

To test a position without constructing all preceding diagonals,
we need explicit formulas for the blocks. For $d\geq0$ they
partition $L_d$ by Lemma~\ref{lem:gap-outcomes}. For $d<0$ we
translate the partition of $L_0$ using Lemma~\ref{lem:nonpositive-diagonals},
which gives $L_d=L_0-d$. The blocks are then
\[
 B_{d,i}=B_{0,i}-d=(i t_n+E_n)-d\qquad(i\geq0).
\]
For every $d\in\mathbb Z$ and $i\geq0$, define the \emph{start}
and \emph{width} of $B_{d,i}$ by
\[
 s_{d,i}=\min B_{d,i},\qquad w_{d,i}=\max B_{d,i}-s_{d,i}.
\]
Thus, $w_{d,i}$ measures the distance from the first index to the last.
The block contains $1+w_{d,i}/2$ indices, since successive indices
differ by two. In particular, a singleton has width $0$.

\smallskip
\noindent\emph{The two recurrences.}
Let $d\geq1$. By Step~1 in the proof of
Lemma~\ref{lem:recursive-construction}, the block $B_{d-1,i}$ gives
\[
 I_{d,i}=[s_{d-1,i}+n,\ s_{d-1,i}+w_{d-1,i}+n+1].
\]
The first gap $[0,n-1]$ gives $s_{d,0}=0$ and
$w_{d,0}=2\lfloor(n-1)/2\rfloor$. For $i\geq1$ the gap
$G_{d,i}$ lies between $I_{d,i-1}$ and $I_{d,i}$.
The former determines where the block starts, and the latter
determines how far it can extend.

The first index of the gap belongs to the block. Hence,
\[
 s_{d,i}=\max I_{d,i-1}+1=s_{d-1,i-1}+w_{d-1,i-1}+n+2.
\]
The last index of the gap need not belong to the block. Its
distance from the start is
\[
 \max G_{d,i}-s_{d,i}=\min I_{d,i}-1-s_{d,i}
                     =n-1+(s_{d-1,i}-s_{d,i}).
\]
The width $w_{d,i}$ is the largest even integer at most this
distance. 

\Needspace{8\baselineskip}
\begin{lem}\label{lem:block-formula}
For each $d\in\mathbb Z$, the set $L_d$ is the disjoint union of the
losing blocks
\[
 B_{d,i}=s_{d,i}+E_{w_{d,i}}\qquad(i\geq0),
\]
where the start $s_{d,i}$ and the width $w_{d,i}$ are given in the table.
\begin{center}
\normalfont
\begin{tabular}{@{}lllc@{}}
\toprule
$n$ & Range of $i$ & Start $s_{d,i}$ & Width $w_{d,i}$\\
\midrule
odd  & $i<d$          & $(2n+1)i$      & $n-1$\\
odd  & $d\leq i$      & $(2n+2)i-d$    & $n-1$\\
\midrule
even & $2i<d$         & $2ni$          & $n-2$\\
even & $i<d\leq2i$    & $(2n+4)i-2d$   & $n$\\
even & $d\leq i$      & $(2n+3)i-d$    & $n$\\
\bottomrule
\end{tabular}
\end{center}
\end{lem}
\begin{proof}
We verify both columns of the table simultaneously for all $i\geq0$.
Once they are known, the description of the block follows by taking
every other index from its start to its~end.

\proofpart{Initial diagonals, $d\leq0$}
Since $d\leq i$, only the last row for each parity applies.
The translation $B_{d,i}=(i t_n+E_n)-d$ gives start $i t_n-d$
and width $\max E_n$. This width is $n-1$ for odd $n$ and $n$ for
even $n$. In particular, the table holds on diagonal $0$.

\proofpart{Induction step, $d\geq1$}
Assume that both formulas hold for every block on diagonal $d-1$.
On diagonal $d$ the first gap gives start $0$ and width
$2\lfloor(n-1)/2\rfloor$, namely $n-1$ for odd $n$ and $n-2$ for
even $n$. This proves the formulas for $i=0$. Fix $i\geq1$.

\proofcase{1}{Odd $n$}
Every losing block on diagonal $d-1$ has width $n-1$, so
$s_{d,i}=s_{d-1,i-1}+2n+1$. Subtracting one from both $d$ and $i$
preserves their order. Thus, the two cases in the table give
\[
 \begin{aligned}
 s_{d,i}&=(2n+2)(i-1)-(d-1)+2n+1=(2n+2)i-d &&(d\leq i),\\
 s_{d,i}&=(2n+1)(i-1)+2n+1=(2n+1)i         &&(i<d).
 \end{aligned}
\]

To find the width, compare these starts with $s_{d-1,i}$.
For $d\leq i$ the difference $s_{d-1,i}-s_{d,i}$ is $1$.
For $d>i$ it is $0$, including at $d=i+1$, since the two expressions
agree at $d=i$. Thus, $\max G_{d,i}-s_{d,i}$ is $n$ or $n-1$.
In both cases the largest even integer allowed is $n-1$.

\proofcase{2}{Even $n$}
To compute $s_{d,i}$, we need the width of $B_{d-1,i-1}$. It is
$n$ when $d-1\leq2(i-1)$, that is, when $d<2i$, and $n-2$ when
$d\geq2i$. We determine the width of $B_{d,i}$ separately~below.

\proofsubcase{a}{$d\leq i$}
Here $d-1\leq i-1$. The block $B_{d-1,i-1}$ starts at
$(2n+3)(i-1)-(d-1)$. Adding its width $n$ and then $n+2$ gives
\[
 s_{d,i}=(2n+3)(i-1)-(d-1)+n+(n+2)=(2n+3)i-d.
\]
\proofsubcase{b}{$i<d<2i$}
Here $i-1<d-1\leq2(i-1)$. The block $B_{d-1,i-1}$
starts at $(2n+4)(i-1)-2(d-1)$, again with width $n$. Hence,
\[
 s_{d,i}=(2n+4)(i-1)-2(d-1)+n+(n+2)=(2n+4)i-2d.
\]
\proofsubcase{c}{$d\geq2i$}
Here $d-1>2(i-1)$. The block $B_{d-1,i-1}$ starts at
$2n(i-1)$ and has width $n-2$, so
\[
 s_{d,i}=2n(i-1)+(n-2)+n+2=2ni.
\]
The split at $d=2i$ in this calculation concerns the width of
the \emph{preceding} block $B_{d-1,i-1}$. In the table for
$B_{d,i}$, equality belongs to the middle row. Its start is correct
there because $(2n+4)i-2(2i)=2ni$.

\proofpart{Width for even $n$}
At the other boundary, $d=i$, the two adjacent formulas also agree, since
\[
 (2n+3)i-i=(2n+4)i-2i=(2n+2)i.
\]
We can therefore subtract the new start from $s_{d-1,i}$ using
the same expression on both diagonals, even when $d-1=i$ or $2i$.
Add $n-1$ to this difference to get the third column below.
The fourth column gives the largest even integer at most that entry.

\begin{center}
\normalfont
\begin{tabular}{@{}lccc@{}}
\toprule
Range & $s_{d-1,i}-s_{d,i}$ & $\max G_{d,i}-s_{d,i}$ & Width\\
\midrule
$d\leq i$    & $1$ & $n$   & $n$\\
$i<d\leq2i$  & $2$ & $n+1$ & $n$\\
$2i<d$       & $0$ & $n-1$ & $n-2$\\
\bottomrule
\end{tabular}
\end{center}

This proves both formulas and completes the~induction.
\end{proof}

The table in Lemma~\ref{lem:block-formula} takes a block number $i$
as input. In a game we know $k$ and $d$, but we do not know whether
$k$ belongs to any block. The next table replaces each condition on
$i$ by a condition on $k$. A single division then gives a candidate
block number as quotient and an offset as remainder.

\Needspace{8\baselineskip}
\begin{thm}[Congruence criterion]\label{thm:congruence-criterion}
For $n\geq1$ and $(x,y)\in\mathbb N^2$, put $k=\lfloor y/2\rfloor$
and $d=x-k$. Choose the row of the table determined by the parity
of $n$ and the range of $k$. With $r$ and $w$ from that row, one has
\[
 (x,y)\in P_n
 \quad\Longleftrightarrow\quad
 r\text{ is even and }r\leq w .
\]
\begin{center}
\normalfont
\begin{tabular}{@{}lllc@{}}
\toprule
$n$ & Range of $k$ & Remainder $r$ & Upper bound $w$\\
\midrule
odd  & $k<(2n+1)d$        & $k\bmod(2n+1)$       & $n-1$\\
odd  & $k\geq(2n+1)d$     & $x\bmod(2n+2)$       & $n-1$\\
\midrule
even & $k<nd$             & $k\bmod(2n)$         & $n-2$\\
even & $nd\leq k<(2n+2)d$ & $(k+2d)\bmod(2n+4)$  & $n$\\
even & $k\geq(2n+2)d$     & $x\bmod(2n+3)$       & $n$\\
\bottomrule
\end{tabular}
\end{center}
\end{thm}
\begin{proof}
We first check that the table selects a unique row.

\proofsubcase{a}{$d\leq0$}
All cutoffs are nonpositive, and $k\geq0$. Only the last row for the
given parity applies, including when $d=k=0$. For either parity the
criterion is $x\bmod t_n\in E_n$, since $E_{n-1}=E_n$ for odd $n$.
This is the criterion of Lemma~\ref{lem:nonpositive-diagonals}.

\proofsubcase{b}{$d>0$}
For odd $n$ the second row includes $k=(2n+1)d$.
For even $n$ we have $nd<(2n+2)d$ since $d>0$.
The middle row includes $k=nd$ and the last includes $k=(2n+2)d$.
Thus, the ranges partition $\mathbb N$.

\proofpart{From block numbers to coordinates}
It remains to prove the criterion for $d>0$.
By Lemmas~\ref{lem:paired-heights} and~\ref{lem:block-formula},
$(x,y)$ is losing if and only if
\[
 k=s_{d,i}+r\quad\text{for some }i\geq0
 \quad\text{and some }r\in E_{w_{d,i}}.
\]
For example, the middle row for even $n$ gives
\[
 k=(2n+4)i-2d+r
 \quad\Longleftrightarrow\quad k+2d=(2n+4)i+r.
\]
Here $0\leq r\leq n<2n+4$, so the second equality is a division
with quotient $i$ and remainder $r$. The same operation works in
each row because the bound $w$ is smaller than the modulus.
We check that, under each division identity with $0\leq r\leq w$,
the ranges in the two tables~agree.

We use the elementary fact that if $a>0$, $j\in\mathbb Z$ and
$0\leq r<a$, then $aj+r\geq0$ exactly when $j\geq0$.
Indeed, for $j\leq-1$ we have $aj+r\leq-a+r<0$.

\proofcase{1}{Odd $n$}
At $i=d$ the two formulas for the start agree and give $(2n+1)d$.
Subtracting this cutoff from $k$ in the two division identities gives
\[
 k-(2n+1)d=
 \begin{cases}
 (2n+1)(i-d)+r & \text{if }k=(2n+1)i+r,\\
 (2n+2)(i-d)+r & \text{if }x=k+d=(2n+2)i+r.
 \end{cases}
\]
Since $0\leq r\leq n-1$, in either identity we have
$k<(2n+1)d$ exactly when $i<d$, and $k\geq(2n+1)d$ exactly when
$d\leq i$.

\Needspace{6\baselineskip}
\proofcase{2}{Even $n$}
We compare $k$ with the cutoffs $nd$ and $(2n+2)d$ in each of the
three division identities.

\proofsubcase{a}{$k=2ni+r$}
Here $0\leq r\leq n-2$. Since $k-nd=n(2i-d)+r$ and $r<n$,
we have $k<nd$ exactly when $2i<d$.

\proofsubcase{b}{$k+2d=(2n+4)i+r$}
Here $0\leq r\leq n$. Subtracting each cutoff from $k$ gives
\[
 \begin{aligned}
 k-nd      &=(n+2)(2i-d)+r,\\
 k-(2n+2)d &=(2n+4)(i-d)+r.
 \end{aligned}
\]
Since $r<n+2$ and $r<2n+4$, the first difference is nonnegative
exactly when $d\leq2i$, and the second is negative exactly when
$i<d$. Thus, $nd\leq k<(2n+2)d$ exactly when $i<d\leq2i$.

\proofsubcase{c}{$x=k+d=(2n+3)i+r$}
Here $0\leq r\leq n$. Subtracting the upper cutoff gives
\[
 k-(2n+2)d=(2n+3)(i-d)+r.
\]
Since $r<2n+3$, we have $k\geq(2n+2)d$ exactly when $d\leq i$.

\proofpart{Necessity}
If $(x,y)$ is losing, let $i$ be the number of the block containing
$k$. The comparisons above show that the two tables select
corresponding rows. The offset $r=k-s_{d,i}$ is even and at most
$w_{d,i}=w$. Since $w$ is smaller than the modulus, this offset is the
remainder in the selected row.

\Needspace{6\baselineskip}
\proofpart{Sufficiency}
Conversely, suppose the remainder in the selected row is even and
at most $w$. Let $i$ be the quotient. Since $d>0$, the three possible
dividends $k$, $x$, and $k+2d$ are nonnegative, so $i\geq0$. By the same
comparisons, $i$ satisfies the condition in the corresponding row
of Lemma~\ref{lem:block-formula}. The division identity therefore
gives $k=s_{d,i}+r$ with $r\in E_{w_{d,i}}$. Hence, $k\in L_d$ and
$(x,y)\in P_n$.
\end{proof}

For $n=2$ and $y\geq2x$, we have $d\leq0$, so the criterion reduces to
$x\bmod7\in\{0,2\}$. For an example with $d>0$, consider $(13,21)$.
Here $k=10$, $d=3$ and $nd=6\leq10<18=(2n+2)d$. The middle row gives
\[
 k+2d=16=8\cdot2+0.
\]
Thus, $k$ is the first index of $B_{3,2}$ and the position is losing.
For $(14,23)$ we have $k=11$ and again $d=3$. The same row gives
$17=8\cdot2+1$. The remainder is odd, so the position is winning.
Indeed, subtracting $(1,2)$ leaves $(13,21)$ to the opponent.

\section{Presburger definability and uniformity}\label{sec:definability}

For a fixed $n$, the divisions in Theorem~\ref{thm:congruence-criterion}
have fixed moduli. This lets us turn the criterion into a Presburger
formula for $P_n$. We then show why no single formula works for all
$n$, before returning to the explicit semilinear representation
needed in Section~\ref{sec:coloring}.

\subsection{A formula for a fixed game}\label{subsec:fixed-formula}

\begin{proof}[Proof of Main Theorem~\ref{thm:fixed-parameter} (definability)]
Fix $n\geq1$. To express the criterion of
Theorem~\ref{thm:congruence-criterion} in $x,y$, we eliminate $k$ and $d$.

\proofpart{Step 1. Fix the parity of $y$}
For each $\epsilon\in\{0,1\}$ retain the condition
$y\equiv\epsilon\pmod2$. Then $y=2k+\epsilon$ and $d=x-k$, so
\[
 2k=y-\epsilon,\qquad 2d=2x-y+\epsilon,\qquad
 2(k+2d)=4x-y+\epsilon.
\]
Doubling both sides of each range inequality now gives a linear
inequality in $x,y$.

\proofpart{Step 2. Fix a row and an allowed remainder}
In the chosen row of Theorem~\ref{thm:congruence-criterion},
let $u$ be the dividend and $\mu$ the modulus. For $r\in E_w$, the bound
$0\leq r\leq w<\mu$ gives
\[
 u\bmod\mu=r\quad\Longleftrightarrow\quad
 \mu\mid(u-r)\quad\Longleftrightarrow\quad
 2u\equiv2r\pmod{2\mu}.
\]
Doubling the modulus as well as the two sides preserves the
congruence in both directions. Since $u$ is $k$, $x$, or $k+2d$,
we can express $2u$ in $x,y$.

For example, the middle row for even $n$ gives one system for each
$\epsilon\in\{0,1\}$ and $r\in E_n$. The conditions
$nd\leq k<(2n+2)d$ and $(k+2d)\bmod(2n+4)=r$ yield
\[
 \begin{aligned}
 y&\equiv\epsilon\pmod2,\\
 n(2x-y+\epsilon)&\leq y-\epsilon<(2n+2)(2x-y+\epsilon),\\
 4x-y+\epsilon&\equiv2r\pmod{4n+8}.
 \end{aligned}
\]
There are finitely many choices of parity, row, and remainder,
all computable from $n$. By Theorem~\ref{thm:congruence-criterion},
the union of the solution sets of these systems is $P_n$.

\proofpart{Step 3. Write a Presburger formula}
Move negative terms to the opposite side. The modulus $m$ is $2$
for the parity condition and $2\mu$ for the remainder condition.
For nonnegative terms $\alpha,\beta$, the congruence
$\alpha\equiv\beta\pmod m$ is equivalent to \mbox{$\alpha+ma=\beta+mb$}
for some $a,b\in\mathbb N$, since every integer can be written as
$b-a$. For example, the last congruence above becomes
\[
 \exists a\,\exists b\quad
 4x+\epsilon+(4n+8)a=y+2r+(4n+8)b.
\]
Since $n$ is fixed, every product is multiplication by a constant
and can be written as repeated addition. Taking the conjunction
within each system and the disjunction over all systems gives
$\varphi_n(x,y)$.

By Ginsburg and Spanier~\cite[Theorem~1.3]{gs}, this formula already
yields an effective semilinear representation. In
Section~\ref{subsec:linear-families} we construct one directly
and prove the uniqueness~assertion.
\end{proof}

\subsection{The failure of uniform definability}\label{subsec:uniformity}

The moduli in the preceding construction depend on $n$.
Could a different formula work for all $n$? To see why this is
impossible, it suffices to consider the losing positions on $y=2x$.
Put
\[
 X=\{(n,x)\in\mathbb N^2\mid n\geq1,\ (x,2x)\in P_n\}.
\]
For each $n\geq1$, write $X_n=\{x\mid (n,x)\in X\}$. Thus, each vertical
line with first coordinate $n$ in the $(n,x)$ plane corresponds to
one game.

\begin{proof}[Proof of Main Theorem~\ref{thm:nonuniform}]
A uniform formula $\varphi(n,x,y)$ would define $X$ upon replacing
$y$ by $x+x$ and requiring $n\geq1$. By Ginsburg and Spanier~\cite[Theorem~1.3]{gs},
it suffices to show that $X$ is not semilinear.

\proofpart{Step 1. The distance between successive losing blocks}
On $y=2x$ we have $k=x$ and $d=0$. Lemma~\ref{lem:nonpositive-diagonals}
therefore gives, for every $n\geq1$,
\[
 X_n=\bigcup_{i\geq0}(i t_n+E_n).
\]
For fixed $n$, let $x_i=i t_n+\max E_n$ be the last index of block $i$.
The next member of $X_n$ is $(i+1)t_n$. Since $E_n$ consists of
the first $|E_n|$ nonnegative even integers,
\[
 \begin{aligned}
 (i+1)t_n-x_i
 &=t_n-\max E_n\\
 &=n+1+2|E_n|-2(|E_n|-1)=n+3.
 \end{aligned}
\]
Thus, $X_n$ omits the $n+2$ consecutive integers $x_i+1,\ldots,x_i+n+2$.

\proofpart{Step 2. A vertical translation independent of $n$}
Suppose, for a contradiction, that $X$ is semilinear.
Write $X=A_1\cup\cdots\cup A_s$ with each $A_j$ linear, and discard
zero generators. Call a generator \emph{vertical} if it has the form
$(0,v)$ with $v>0$. Take $\delta$ to be a positive common multiple
of all such $v$ across the $s$ lists of generators. If there are no
vertical generators, put $\delta=1$.

Now fix $n\geq1$ and consider $A_j$ on the vertical line through $(n,0)$
(Figure~\ref{fig:sections}).

\proofcase{1}{$A_j$ has a vertical generator $(0,v)$}
Since $v\mid\delta$, we may add $\delta/v$ copies of this generator.
Thus,
\[
 (n,x)\in A_j\quad\Longrightarrow\quad
 (n,x+\delta)=(n,x)+\frac{\delta}{v}(0,v)\in A_j.
\]

\proofcase{2}{$A_j$ has no vertical generator}
Let $(b,c)$ be the base of $A_j$ and $(u_p,v_p)$ its generators,
with \mbox{$1\leq p\leq g$}. Each $u_p\geq1$. For $(n,x)\in A_j$ we have
\[
 n=b+\sum_{p=1}^{g}a_pu_p,\qquad
 x=c+\sum_{p=1}^{g}a_pv_p,\qquad a_p\in\mathbb N .
\]
If $b>n$ there are no such points. Otherwise,
\[
 \sum_{p=1}^{g}a_p\leq\sum_{p=1}^{g}a_pu_p=n-b.
\]
Each $a_p$ has at most $n-b+1$ possible values. There are only
finitely many tuples of coefficients, and each determines a single
$x$. Hence, $A_j$ meets this line in finitely many~points.

\begin{figure}[!htbp]
\centering
\begin{tikzpicture}[x=1pt,y=1pt,font=\footnotesize,
    inner sep=1.3pt,>=stealth,
    axis/.style={->,black!57,line width=.48pt},
    guide/.style={densely dashed,black!55,line width=.5pt},
    trace/.style={draw=deepteal,line width=.9pt,->},
    ptmark/.style={draw=deepteal!95!black,fill=deepteal,circle,inner sep=0pt,minimum size=4.4pt},
    branch/.style={draw=warmink,line width=.96pt,->,shorten >=2.6pt,shorten <=2.2pt}]
\definecolor{deepteal}{RGB}{16,97,100}
\definecolor{warmink}{RGB}{160,76,26}
\foreach \a/\z in {0/83,180/112}{
  \begin{scope}[shift={(\a,0)}]
  \fill[deepteal!7] (\z-5,0) rectangle (\z+5,95);
  \draw[axis] (3,0)--(157,0);
  \draw[axis] (11,-3)--(11,99) node[above] {$x$};
  \draw[guide] (\z,-2)--(\z,98);
  \node[below] at (\z,-4) {$n$};
  \end{scope}
}
\node at (82,117) {\textbf{(a)}\enspace A vertical generator};
\node at (263,117) {\textbf{(b)}\enspace No vertical generator};
\foreach \y/\val in {17/x,46/{x+\delta},75/{x+2\delta}}{
  \draw[black!35,line width=.38pt,densely dotted] (11,\y)--(80,\y);
  \node[anchor=east] at (78,\y) {$\val$};
  \node[ptmark] at (83,\y) {};
}
\draw[trace] (83,20)--(83,43);
\draw[trace] (83,49)--(83,72);
\draw[trace] (83,78)--(83,95);
\node[anchor=west,text=deepteal!85!black] at (90,31.5) {$+(0,\delta)$};
\node[anchor=west,text=deepteal!85!black] at (90,60.5) {$+(0,\delta)$};
\draw[black!28,thin] (171,1)--(171,101);
\draw[guide] (209,0)--(209,19);
\node[below] at (209,-4) {$b$};
\draw[branch] (209,19)--(235,39);
\draw[branch] (235,39)--(266,50);
\draw[branch] (266,50)--(292,70);
\foreach \x/\y in {209/19,235/39,266/50}
  {\draw[warmink,fill=white,line width=.8pt] (\x-2,\y-2) rectangle (\x+2,\y+2);}
\draw[warmink,fill=warmink] (290,68) rectangle (294,72);
\draw[branch,dashed] (292,70)--(323,81);
\node[anchor=south] at (210,23) {$(b,c)$};
\node[anchor=south east] at (290,73) {$(n,x)$};
\draw[warmink!62,densely dotted] (323,0)--(323,79);
\node[below,text=warmink] at (323,-4) {$n+u_p$};
\end{tikzpicture}
\caption{The two cases in Step~2. In (a), adding $\delta/v$ copies of $(0,v)$
moves a point up by $\delta$ on the same line. In (b), each step moves
at least one unit to the right, so at most $n-b$ steps can lead to the
line.}\label{fig:sections}
\end{figure}
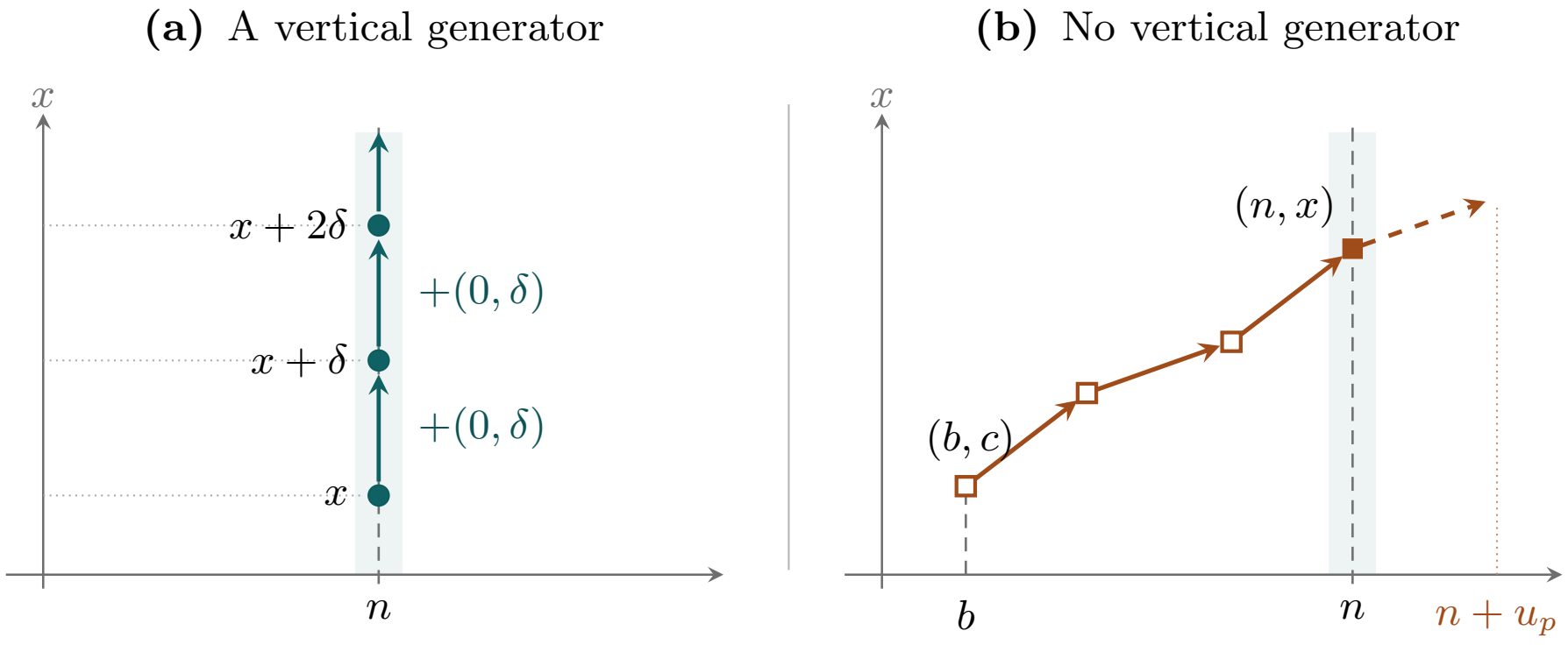

\proofpart{Step 3. Choose the game $n=\delta$}
The choice of $\delta$ in Step~2 depends only on the generators of
the sets $A_j$. We may therefore take $n=\delta$.
The line with first coordinate $n$ contains infinitely many points
$(n,x_i)$ of $X$. Since there are only $s$ sets $A_j$, one of them
must contain infinitely many of these points. By Case~2, this $A_j$
has a vertical generator. Choose any $(n,x_i)$ in it. Case~1 gives
$x_i+\delta\in X_n$, whereas Step~1 gives
\[
 x_i<x_i+\delta=x_i+n<x_i+n+3=(i+1)t_n.
\]
This places $x_i+\delta$ strictly between two consecutive members
of $X_n$,\newline
a contradiction~(Figure~\ref{fig:period-gap}).
\end{proof}

\begin{figure}[!htbp]
\centering
\begin{tikzpicture}[x=1pt,y=1pt,font=\footnotesize,inner sep=1.4pt,
  >=stealth,
  losing/.style={circle,draw=jade!90!black,fill=jade,inner sep=0pt,minimum size=5.2pt},
  winning/.style={circle,draw=umber,line width=.9pt,fill=white,inner sep=0pt,minimum size=5.2pt}]
\definecolor{jade}{RGB}{16,97,100}
\definecolor{umber}{RGB}{160,76,26}
\fill[jade!8] (1,-8) rectangle (46,8);
\fill[umber!9] (46,-8) rectangle (263,8);
\fill[jade!8] (263,-8) rectangle (334,8);
\draw[black!60,line width=.52pt,->] (0,0)--(337,0);
\foreach \x in {13,89,322}{\node[fill=white,inner xsep=2pt,inner ysep=0pt] at (\x,0) {$\cdots$};}
\node[losing] at (31,0) {};
\node[losing] at (278,0) {};
\foreach \x in {158,198,238}{\node[winning] at (\x,0) {};}
\draw[umber,line width=.65pt] (158,0) circle[radius=5pt];
\draw[->,line width=.82pt,black!83] (31,10) to[out=43,in=137] node[above] {$n=\delta$} (158,10);
\draw[|<->|,line width=.52pt,black!72] (158,17)--node[above] {$3$} (278,17);
\node[below] at (31,-9) {$x_i$};
\node[below,text=umber] at (158,-9) {$x_i+\delta$};
\node[below] at (278,-9) {$(i+1)t_n$};
\draw[black!68,line width=.55pt] (31,-25)--(31,-30)--(278,-30)--(278,-25);
\node[fill=white,inner xsep=5pt] at (154.5,-30) {$n+3$};
\end{tikzpicture}
\caption{The line $y=2x$ for $n=\delta$. Filled and open circles mark losing
and winning positions, respectively. The translated index $x_i+\delta$
lies three units to the left of the next losing index $(i+1)t_n$.
The spacing is schematic.}\label{fig:period-gap}
\end{figure}
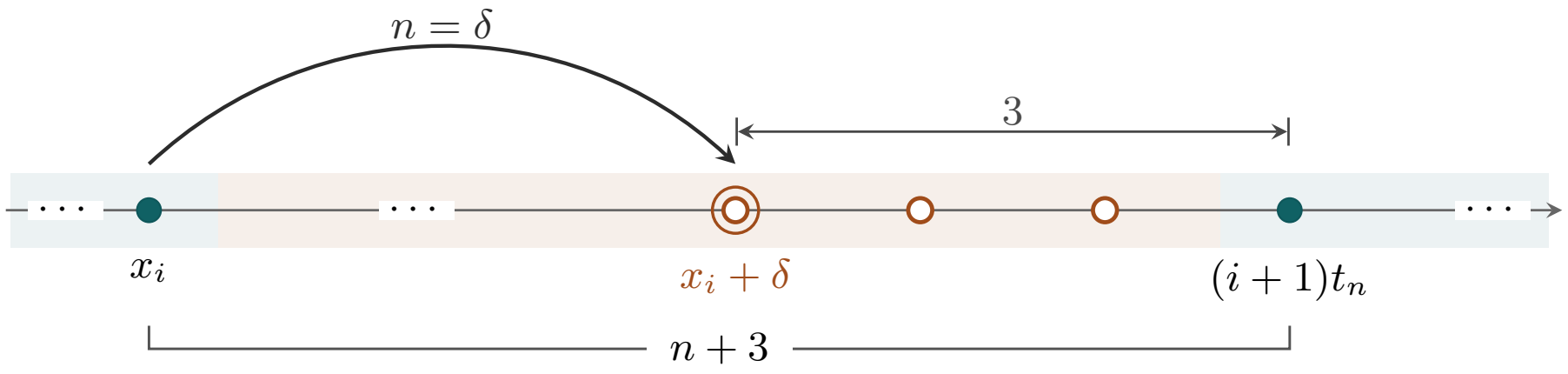

\smallskip
\noindent\emph{Recovering the parameter.}
The first coordinates of the points of $P_n$ on $y=2x$ form $X_n$.
Within each block of size at least two, consecutive indices differ
by $2$. From the last index
of one block to the first of the next, the difference is $n+3$.
Subtracting $3$ from the largest difference between consecutive
members of $X_n$ thus recovers $n$, even for singleton blocks.
In particular, $P_n=P_m$ if and only if $n=m$.

\subsection{An explicit semilinear representation}\label{subsec:linear-families}

Fix $n$ and return from $y=2x$ to the whole board. To compare the
generators with the coloring rules of Figure~17 in~\cite{lsy}, we
derive them directly from the blocks. Fix a block number $i$ and
an offset $r$, and vary $d$. Whenever $r\in E_{w_{d,i}}$, the
corresponding point satisfies
\[
 k=s_{d,i}+r,\qquad x=s_{d,i}+r+d.
\]
Write $\vect a=(1,1)$, $\vect e_1=(1,0)$ and $\vect e_2=(0,1)$.
The formula for the start changes at $d=i$ and, for even $n$,
also at $d=2i$. The points at these boundaries explain the choice
of vectors below. At $d=i$ we have $s_{i,i}=(t_n-1)i$, so
\[
 (x,k)=i\vect u_n+r\vect a,\qquad \vect u_n=(t_n,t_n-1).
\]
For even $n$, at $d=2i$ we have $s_{2i,i}=2ni$, so
\[
 (x,k)=i\vect v_n+r\vect a,\qquad \vect v_n=(2n+2,2n).
\]

For a fixed offset $r$, increasing $i$ by one adds $\vect u_n$ along
$d=i$ and, for even $n$, $\vect v_n$ along $d=2i$. We shall obtain
the points between these boundaries by replacing one copy of
$\vect u_n$ at a time by $\vect v_n$.

\Needspace{8\baselineskip}
\begin{prop}\label{prop:linear-families}
For each $n\geq1$, the following lists describe exactly the points
$(x,k)$ of $\widehat P_n$. Put $d=x-k$. All coefficients are
nonnegative integers, and $r\in E_n$ unless otherwise indicated.
Each point occurs in just one row of the applicable list, with unique
coefficients.

For odd $n$ the two rows are
\begin{equation}\label{eq:odd-linear}
 \begin{array}{@{}c@{\enspace}l@{\quad}l@{\quad}l@{}}
 \textup{(a)}& d\geq i & i\vect u_n+r\vect a+z\vect e_1 & z\geq0,\\
 \textup{(b)}& d<i     & i\vect u_n+r\vect a+z\vect e_2 & z\geq1.
 \end{array}
\end{equation}
For even $n$ there are three rows. In row~\textup{(b)}, $i=q+j$.
\begin{equation}\label{eq:even-linear}
 \begin{array}{@{}c@{\enspace}l@{\quad}l@{\quad}l@{}}
 \textup{(a)}& d>2i          & i\vect v_n+r\vect a+z\vect e_1 & z\geq1,\ r\in E_{n-2},\\
 \textup{(b)}& i\leq d\leq2i & q\vect u_n+j\vect v_n+r\vect a & q,j\geq0,\\
 \textup{(c)}& d<i           & i\vect u_n+r\vect a+z\vect e_2 & z\geq1.
 \end{array}
\end{equation}
\end{prop}
\begin{proof}
By Lemma~\ref{lem:block-formula}, each losing position determines
$d=x-k$, a unique block number $i$, and a unique offset
$r=k-s_{d,i}$. We give a reversible change of parameters in each
range of $d$. We start with the range common to both lists.

\proofcase{1}{$d<i$ for either parity}
Here $s_{d,i}=i t_n-d$ and $r\in E_n$, since $E_{n-1}=E_n$
when $n$ is odd. Put $z=i-d$. Then
\[
 x=i t_n+r,\qquad k=i t_n-d+r=(t_n-1)i+r+z.
\]
These are the points on the vertical ray above
$i\vect u_n+r\vect a$, excluding its endpoint. Conversely, $z\geq1$
gives $d=i-z<i$ and the displayed coordinates. This proves
row~\textup{(b)} of~\eqref{eq:odd-linear} and row~\textup{(c)} of~\eqref{eq:even-linear},
including all negative diagonals.

\proofcase{2}{Odd $n$ and $d\geq i$}
The start is $(t_n-1)i$, including at $d=i$, and the width is $n-1$.
Put $z=d-i$. Then
\[
 k=(t_n-1)i+r,\qquad x=k+d=i t_n+r+z.
\]
Conversely, each $z\geq0$ gives $d=i+z\geq i$ and this same $k$.
This is the horizontal ray in row~\textup{(a)} of~\eqref{eq:odd-linear}.
It includes the endpoint omitted in Case~1.

\proofcase{3}{Even $n$ and $d\geq i$}
For $d>2i$ the points form a horizontal ray. Between $d=i$ and
$d=2i$ they form a finite sequence joining the two boundary points.

\proofsubcase{a}{$d>2i$}
The start stays at $2ni$, but the width drops from $n$ to $n-2$.
Thus, the offset $n$ is allowed at $d=2i$ and is lost immediately
afterwards. Put $z=d-2i$. For $r\in E_{n-2}$ we obtain
\[
 k=2ni+r,\qquad x=(2n+2)i+r+z .
\]
Conversely, each $z\geq1$ gives $d=2i+z>2i$ and $k-2ni=r$.
This gives row~\textup{(a)} of~\eqref{eq:even-linear}.

\proofsubcase{b}{$i\leq d\leq2i$}
The start is $(2n+4)i-2d$ throughout this range, including at
$d=i$, where it equals $(2n+2)i$. The width is $n$. As $d$ increases
by one, $k$ decreases by two and $x=k+d$ decreases by one. The
displacement is $(-1,-2)=\vect v_n-\vect u_n$. Starting at $d=i$
and taking $j=d-i$ such steps gives
\[
 \begin{aligned}
 (x,k)&=i\vect u_n+r\vect a+j(\vect v_n-\vect u_n)\\
      &=(i-j)\vect u_n+j\vect v_n+r\vect a.
 \end{aligned}
\]
Each step replaces one copy of $\vect u_n$ by one copy of $\vect v_n$.
The number of copies left is $q=i-j=2i-d$. Thus
\[
 j=d-i,\quad q=2i-d
 \qquad\Longleftrightarrow\qquad
 i=q+j,\quad d=q+2j.
\]
The inequalities $i\leq d\leq2i$ are exactly $j\geq0$ and $q\geq0$.
Conversely, given $q,j\geq0$, the vector in
row~\textup{(b)} of~\eqref{eq:even-linear} satisfies
$x-k=q+2j$. Its second coordinate is
\[
 k=(2n+2)q+2nj+r
   =(2n+4)(q+j)-2(q+2j)+r=s_{d,i}+r.
\]
This proves the middle row. The choices $j=0$ and $q=0$ give
the two endpoints. They coincide when $i=0$.

\proofpart{Uniqueness}
For fixed $n$ and $i$ the ranges of $d$ partition $\mathbb Z$.
The recovered values $d,i,r$ therefore determine the row.
In it, either $z$ or the pair $(q,j)$ is determined by $d$ and $i$.
This proves uniqueness.
\end{proof}

\Needspace{8\baselineskip}
\begin{proof}[Completion of the proof of Main Theorem~\ref{thm:fixed-parameter}]
Fix an allowed offset $r$ in any row of
Proposition~\ref{prop:linear-families}. This gives a linear set.
Writing $\mathbb N\vect u=\{m\vect u\mid m\in\mathbb N\}$, we obtain
from the first two rows of~\eqref{eq:even-linear}, respectively,
\[
 (r\vect a+\vect e_1)+\mathbb N\vect v_n+\mathbb N\vect e_1,
 \qquad
 r\vect a+\mathbb N\vect u_n+\mathbb N\vect v_n.
\]
In the first row, $z\geq1$, so we put one copy of $\vect e_1$
in the base and let its coefficient $z-1$ range over $\mathbb N$.
The same argument applies to the rows with $z\vect e_2$.
There are finitely many rows and offsets. By the uniqueness in
Proposition~\ref{prop:linear-families}, their linear sets are disjoint
and the coefficients in each are unique.

To return to the original board, put $\lambda(x,k)=(x,2k)$.
By Lemma~\ref{lem:paired-heights},
\begin{equation}\label{eq:lift-linear}
 P_n=\bigcup_{\epsilon\in\{0,1\}}
 \bigl((0,\epsilon)+\lambda(\widehat P_n)\bigr).
\end{equation}
Apply $\lambda$ to every base and generator, then add $(0,\epsilon)$
to each resulting base. The parity of $y$ recovers $\epsilon$, and
$(x,y)$ then determines $(x,k)$. Thus, the two copies are disjoint
and every representation remains unique. All bases and generators
are computable from $n$.
\end{proof}

\section{The coloring for \texorpdfstring{$n=2$}{n = 2}}\label{sec:coloring}

For $n=2$ the generators of Section~\ref{subsec:linear-families}
have a direct interpretation in Figure~17 of~\cite{lsy}.
They record the displacements along coloring paths.
On the original board put

\[
 \vect g=(2,4),\qquad \vect c=(7,12),\qquad \vect b=(6,8).
\]
The step from purple to green adds $\vect g$ and the return step
adds $\vect c-\vect g=(5,8)$. Thus, a complete cycle adds $\vect c$.
A step to blue, including a step from blue to blue, adds $\vect b$.
Since $t_2=7$, the vectors of
Section~\ref{subsec:linear-families} satisfy
\[
 \lambda(2\vect a)=\vect g,\qquad
 \lambda(\vect u_2)=\lambda(7,6)=\vect c,\qquad
 \lambda(\vect v_2)=\lambda(6,4)=\vect b.
\]
We now locate the three rows of~\eqref{eq:even-linear} on the original
board and check which combinations of these vectors the rules allow.

\subsection{The losing positions in the three regions}
\begin{figure}[!htbp]
\centering
\begin{tikzpicture}[x=3.05mm,y=2.20mm,font=\footnotesize,
  pur/.style={draw=violet!85!black,fill=violet!85!black},
  grn/.style={draw=green!37!black,fill=green!40!black},
  blu/.style={draw=blue!65!black,fill=white,line width=.62pt},
  redmark/.style={draw=red!72!black,fill=white,line width=.58pt},
  ochre/.style={draw=orange!65!black,line width=.83pt}]
\newcommand{\markP}[2]{\draw[pur] ([yshift=1.85pt]#1,#2)--
  ([xshift=1.85pt]#1,#2)--([yshift=-1.85pt]#1,#2)--
  ([xshift=-1.85pt]#1,#2)--cycle;}
\newcommand{\markG}[2]{\draw[grn] ([yshift=2.0pt]#1,#2)--
  ([xshift=1.85pt,yshift=-1.3pt]#1,#2)--
  ([xshift=-1.85pt,yshift=-1.3pt]#1,#2)--cycle;}
\newcommand{\markB}[2]{\draw[blu] (#1,#2) circle[radius=1.53pt];}
\newcommand{\markR}[2]{\draw[redmark] ([xshift=-1.37pt,yshift=-1.37pt]#1,#2)
  rectangle ([xshift=1.37pt,yshift=1.37pt]#1,#2);}
\newcommand{\markY}[2]{\draw[ochre] ([xshift=-1.65pt]#1,#2)--([xshift=1.65pt]#1,#2)
  ([yshift=-1.65pt]#1,#2)--([yshift=1.65pt]#1,#2);}
\foreach \i in {4,8,12,16} {\draw[black!13] (\i,0)--(\i,28);}
\foreach \i in {4,8,12,16,20,24,28} {\draw[black!13] (0,\i)--(18,\i);}
\begin{scope}
 \clip (0,0) rectangle (18,28);
 \draw[black!65,dashed,line width=.55pt] (0,0)--(18,24);
 \draw[black!75,densely dotted,line width=.82pt] (0,2)--(17,{12*17/7+2});
\end{scope}
\draw[->,black!75] (-.6,0)--(19.3,0) node[right] {$x$};
\draw[->,black!75] (0,-.6)--(0,29.3) node[above] {$y$};
\foreach \i in {4,8,12,16} {\node[below] at (\i,-.18) {$\i$};}
\foreach \i in {4,8,12,16,20,24,28} {\node[left] at (-.25,\i) {$\i$};}
\node[below left] at (-.15,-.15) {$0$};
\foreach \xx/\yy in {0/0,0/1,7/12,7/13,14/24,14/25} {\markP{\xx}{\yy}}
\foreach \xx/\yy in {2/4,2/5,9/16,9/17,16/28} {\markG{\xx}{\yy}}
\foreach \xx/\yy in {1/0,1/1,2/0,2/1,3/0,3/1,4/0,4/1,5/0,5/1,6/0,6/1,6/8,6/9,7/0,7/1,7/8,7/9,8/0,8/1,8/8,8/9,8/12,8/13,9/0,9/1,9/8,9/9,10/0,10/1,10/8,10/9,11/0,11/1,11/8,11/9,12/0,12/1,12/8,12/9,12/16,12/17,13/0,13/1,13/8,13/9,13/16,13/17,13/20,13/21,14/0,14/1,14/8,14/9,14/16,14/17,14/20,14/21,15/0,15/1,15/8,15/9,15/16,15/17,15/24,15/25,16/0,16/1,16/8,16/9,16/16,16/17,17/0,17/1,17/8,17/9,17/16,17/17,18/0,18/1,18/8,18/9,18/16,18/17,18/24,18/25} {\markB{\xx}{\yy}}
\foreach \xx/\yy in {0/2,0/3,0/4,0/5,0/6,0/7,0/8,0/9,0/10,0/11,0/12,0/13,0/14,0/15,0/16,0/17,0/18,0/19,0/20,0/21,0/22,0/23,0/24,0/25,0/26,0/27,0/28,7/14,7/15,7/16,7/17,7/18,7/19,7/20,7/21,7/22,7/23,7/24,7/25,7/26,7/27,7/28,14/26,14/27,14/28} {\markR{\xx}{\yy}}
\foreach \xx/\yy in {2/6,2/7,2/8,2/9,2/10,2/11,2/12,2/13,2/14,2/15,2/16,2/17,2/18,2/19,2/20,2/21,2/22,2/23,2/24,2/25,2/26,2/27,2/28,9/18,9/19,9/20,9/21,9/22,9/23,9/24,9/25,9/26,9/27,9/28} {\markY{\xx}{\yy}}
\markP{22}{24}\node[anchor=west] at (23,24) {Purple};
\markG{22}{21}\node[anchor=west] at (23,21) {Green};
\markB{22}{18}\node[anchor=west] at (23,18) {Blue};
\markR{22}{15}\node[anchor=west] at (23,15) {Red};
\markY{22}{12}\node[anchor=west] at (23,12) {Yellow};
\draw[black!65,dashed,line width=.55pt] (21,7.5)--(23,7.5);
\node[anchor=west] at (23.6,7.5) {$3y=4x$};
\draw[black!75,densely dotted,line width=.82pt] (21,4.5)--(23,4.5);
\node[anchor=west] at (23.6,4.5) {$7y=12x+14$};
\end{tikzpicture}
\caption{The losing positions for $n=2$ in $0\leq x\leq18$, $0\leq y\leq28$. Each symbol gives the color assigned by the rules. Unmarked lattice points are winning.}\label{fig:whole-color}
\end{figure}
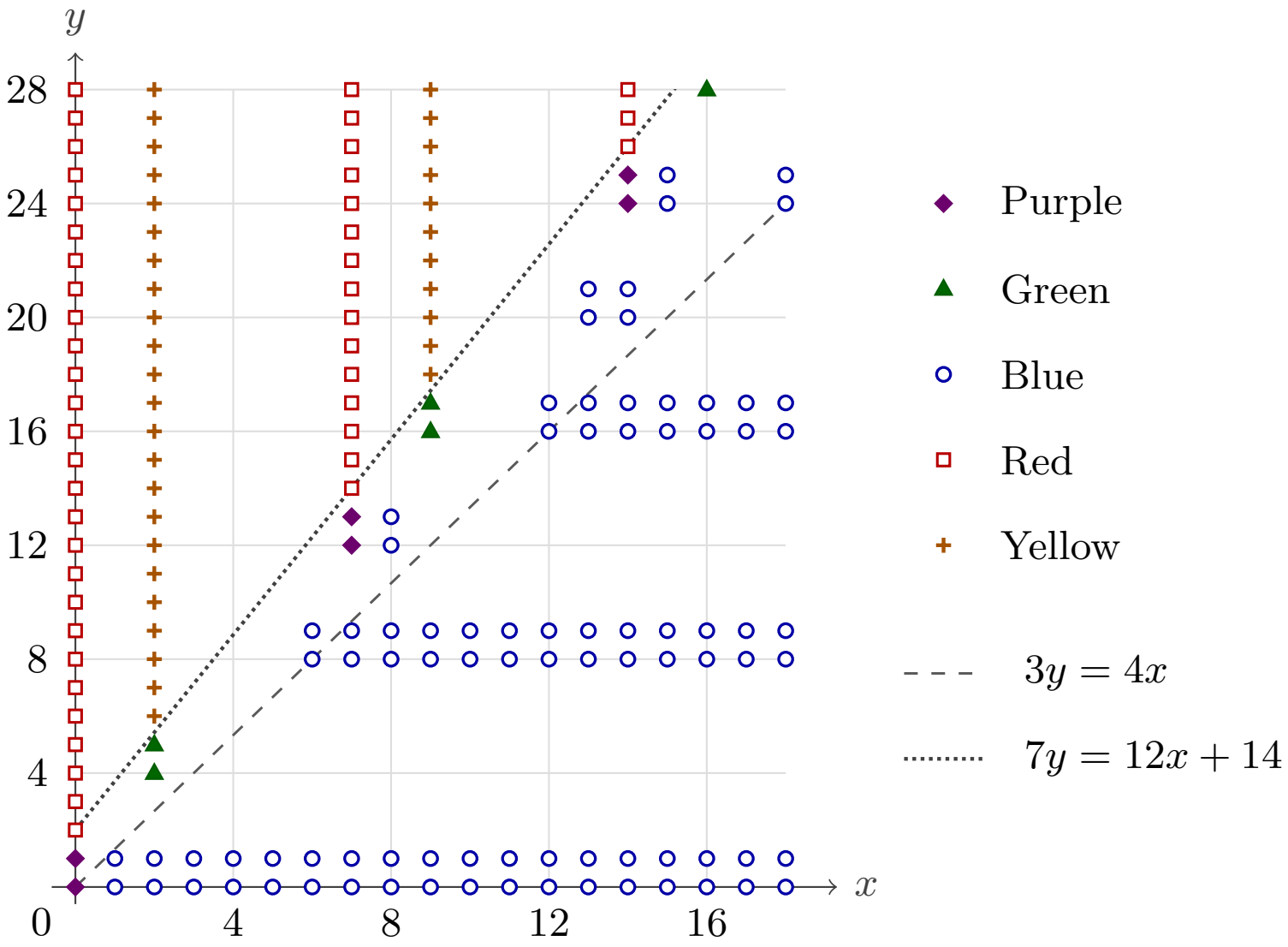

The caption of Figure~17 in~\cite{lsy} specifies the slopes $4/3$
and $12/7$. We take the lower line through the purple seed $(0,0)$
parallel to $\vect b$, and the upper line through the red seed $(0,2)$
parallel to $\vect c$. Thus, we partition $\mathbb N^2$ into the sets
\begin{equation}\label{eq:regions}
 \begin{aligned}
 L&=\{(x,y)\mid 3y<4x\},\\
 M&=\{(x,y)\mid 3y\geq4x,\ 7y<12x+14\},\\
 U&=\{(x,y)\mid 7y\geq12x+14\}.
 \end{aligned}
\end{equation}
The inequality $4x/3<12x/7+2$ holds for every $x\geq0$, so the
three regions are disjoint and cover the board. Points on the lower line belong to $M$ and points on the
upper line to $U$. Figure~\ref{fig:whole-color} uses this convention.

\Needspace{8\baselineskip}
\begin{lem}\label{lem:three-color-sets}
In the following sets $i,q,j,\ell$ range over $\mathbb N$ and
$\eta,\epsilon$ range over $\{0,1\}$, subject to the indicated bounds.
The three parts of $P_2$ are
\begin{align}
 P_2\cap L&=\{(\ell,\epsilon)+i\vect b\mid \ell\geq1\},\label{eq:lower-colored}\\
 P_2\cap M&=\{(0,\epsilon)+q\vect c+\eta\vect g+j\vect b\},\label{eq:middle-colored}\\
 P_2\cap U&=\{(0,\ell)+i\vect c+\eta\vect g\mid \ell\geq2\}.\label{eq:upper-colored}
\end{align}
Within each line the parameters occurring in the expression are unique.
\end{lem}
\begin{proof}
By~\eqref{eq:lift-linear}, we apply $\lambda$ to each row
of~\eqref{eq:even-linear} and add $(0,\epsilon)$.
The allowed offsets are $E_0=\{0\}$ in row~\textup{(a)} and
$E_2=\{0,2\}$ in rows~\textup{(b)} and~\textup{(c)}. In the latter
two rows put $r=2\eta$ with $\eta\in\{0,1\}$.

To locate the points in each row, we record how adding each
vector changes the two linear expressions in~\eqref{eq:regions}.

\[
 \begin{array}{@{}crrr@{}}
 \toprule
    &\vect b&\vect c&\vect g\\
 \midrule
 3y-4x  &0&8&4\\
 7y-12x &-16&0&4\\
 \bottomrule
 \end{array}
\]

\proofcase{1}{Row \textup{(a)} and the lower region $L$}
Since $r=0$ and $\lambda(z\vect e_1)=(z,0)$, this row gives
$(z,\epsilon)+i\vect b$ for $z\geq1$. Setting $\ell=z$ gives exactly
the expressions in~\eqref{eq:lower-colored}. They all lie in $L$, since
\[
 3y-4x=3\epsilon-4\ell\leq3-4=-1.
\]

\proofcase{2}{Row \textup{(b)} and the middle region $M$}
The expression $q\vect u_2+j\vect v_2+2\eta\vect a$ gives
$(0,\epsilon)+q\vect c+\eta\vect g+j\vect b$. Here $q,j$ range
independently over $\mathbb N$. Both inequalities for $M$ hold, since
\[
 \begin{aligned}
 3y-4x  &=3\epsilon+8q+4\eta\geq0,\\
 7y-12x &=7\epsilon+4\eta-16j\leq11<14.
 \end{aligned}
\]

\proofcase{3}{Row \textup{(c)} and the upper region $U$}
Since $\lambda(z\vect e_2)=(0,2z)$, we obtain
$(0,\ell)+i\vect c+\eta\vect g$ with $\ell=2z+\epsilon$ and $z\geq1$.
Conversely, each $\ell\geq2$ gives exactly one such pair $(z,\epsilon)$
by division by $2$. All these points lie in $U$, since
\[
 7y-12x=7\ell+4\eta\geq14.
\]

\proofpart{Exhaustion and uniqueness}
The rows together give all of $P_2$. Since they lie in disjoint
regions, each gives the entire intersection with its region.
The parity of $y$ recovers $\epsilon$, and compressing the point
recovers $(x,k)$. Proposition~\ref{prop:linear-families} now determines
the row and its coefficients uniquely. The substitutions above are
reversible, which proves the uniqueness claimed in the lemma.
\end{proof}

The bounds in the proof also show why there is some freedom in
the upper cutoff. On $P_2\cap M$ we have $7y-12x\leq11$, and on
$L$ we have $7y-12x<0$. Hence, all points with $7y-12x=12$ or $13$
are winning. Replacing $14$ by either value in~\eqref{eq:regions}
leaves the three losing sets unchanged.

\subsection{The endpoints of the coloring rules}

It remains to identify the sets in Lemma~\ref{lem:three-color-sets}
with the endpoints of coloring paths. A path starts at a prescribed
seed and applies the rules of Figure~17 in~\cite{lsy} zero or more
times. A game move may cross a boundary, as the move from $(4,8)\in M$
to $(0,2)\in U$ shows. We shall see that every coloring path stays
in the region of its seed.

\Needspace{8\baselineskip}
\begin{proof}[Proof of Main Theorem~\ref{thm:figure17}]
We treat the three regions in the order of~\eqref{eq:lower-colored}--\eqref{eq:upper-colored}.

\proofcase{1}{Lower region $L$}
Each blue seed $(\ell,\epsilon)$ with $\ell\geq1$ admits only the
blue step $\vect b$. After $i$ steps we reach $(\ell,\epsilon)+i\vect b$.
Every $i\geq0$ is allowed, so the endpoints are precisely
$P_2\cap L$ by~\eqref{eq:lower-colored}. All are blue.

\proofcase{2}{Middle region $M$}
\proofsubcase{a}{From a path to its coefficients}
Start at a purple seed $(0,\epsilon)$. Before the first blue step,
if any, the colors alternate between purple and green.
Group the alternating steps in pairs. Each complete pair returns to
purple and adds $\vect g+(\vect c-\vect g)=\vect c$. If $q$ is
the number of pairs, the alternating part contributes
\[
 q\vect c+\eta\vect g,\qquad
 \eta=\begin{cases}
 0 &\text{if it ends at purple},\\
 1 &\text{if it ends at green}.
 \end{cases}
\]
From either a purple or a green point one can reach a blue point
by adding $\vect b$. Thereafter every step adds $\vect b$.
If $j$ is the total number of these steps, the endpoint is
\[
 (0,\epsilon)+q\vect c+\eta\vect g+j\vect b.
\]
Here $j=0$ if the path never reaches blue. Thus, $C\subseteq P_2\cap M$
by~\eqref{eq:middle-colored}.

\proofsubcase{b}{From coefficients to a path}
Given a point of $P_2\cap M$, take its coefficients
in~\eqref{eq:middle-colored}. Starting at $(0,\epsilon)$, make $q$
complete cycles and take one further $\vect g$ step if $\eta=1$.
If $j=0$, stop here. If $j\geq1$, take one step to a blue point and
then $j-1$ further blue steps. Taking $q=j=\eta=0$ gives the seed
itself. Thus, $P_2\cap M\subseteq C$, so $C=P_2\cap M$.

\proofsubcase{c}{The color of the endpoint}
By uniqueness in Lemma~\ref{lem:three-color-sets}, the endpoint
determines $j$ and $\eta$. Its color is therefore unique.
\[
 \begin{array}{@{}cccc@{}}
 \toprule
 \text{Condition}&j=0,\ \eta=0&j=0,\ \eta=1&j\geq1\\
 \midrule
 \text{Color}&\text{purple}&\text{green}&\text{blue}\\
 \bottomrule
 \end{array}
\]

\proofcase{3}{Upper region $U$}
Each path starts at a red seed $(0,\ell)$ with $\ell\geq2$.
The step to yellow adds $\vect g$, and the step back to red adds
$\vect c-\vect g$. A path of length $2i+\eta$, with
$\eta\in\{0,1\}$, thus ends at $(0,\ell)+i\vect c+\eta\vect g$.
Conversely, taking $2i+\eta$ steps realizes every expression
in~\eqref{eq:upper-colored}. The unique value of $\eta$ gives red
for $0$ and yellow for $1$.

Every initial segment of a path obeys the same rules. Applying the
calculation to each such segment shows that every intermediate
point lies in the prescribed region.
\end{proof}

\smallskip
\noindent\emph{Recovering a path from the congruence criterion.}
The proof also tells us how to reach a given losing position in
$M$. In row~\textup{(b)} of~\eqref{eq:even-linear} we have $i=q+j$
and $d=q+2j$. The division in Theorem~\ref{thm:congruence-criterion}
recovers $i$ and $r$, so
\[
 q=2i-d,\qquad j=d-i,\qquad \eta=r/2 .
\]
For $(13,21)$ we found $d=3$, $i=2$ and $r=0$ in
Section~\ref{subsec:blocks}. Thus, $q=j=1$, $\eta=0$ and $\epsilon=1$.
One complete cycle followed by one blue step gives
\[
 (0,1)\xrightarrow{\vect g}(2,5)
       \xrightarrow{\vect c-\vect g}(7,13)
       \xrightarrow{\vect b}(13,21).
\]

\section{Conclusion}\label{sec:conclusion}

From the starts and widths of the losing blocks we can compute,
for each $n$, a congruence criterion for $P_n$ and a representation of
$P_n$ as a finite disjoint union of linear sets. For $n=2$ the
generators explain why the coloring rules of Figure~17 in~\cite{lsy}
work in all three~regions.

In passing from the game of Figure~17 to $S_n$, we kept the first
move fixed at $(1,2)$ and the third equal to the sum of the first
two. It is natural to ask how far the definability result for a
fixed game extends when all three moves can be chosen freely.

\Needspace{6\baselineskip}
\begin{oqu}
Let $S$ consist of three distinct pairs of nonnegative integers,
each pair having at least one positive coordinate. In the two-heap
normal-play subtraction game with move set $S$, is the set of losing
positions always Presburger-definable?
\end{oqu}

By the theorem of Ginsburg and Spanier, this is the restriction
of the semilinearity conjecture of Gurvich and Vyalyi~\cite[Conjecture~2]{gv}
to two heaps and three moves. Larsson, Saha, and Yokoo~\cite[Conjecture~49]{lsy}
conjecture that every such game admits an outcome segmentation
with prescribed geometric properties. Here we ask only for a finite
union of linear sets for each fixed $S$.

\proofpart{Why the recursion depends on the moves}
To see where the restrictions enter the proof, recall the
construction of the excluded intervals in Section~\ref{sec:criterion}.
After compression, the second and third moves both decrease $d$ by
one and decrease $k$ by $n$ and $n+1$, respectively. Thus, for $d\geq1$,
\[
 I_d=(L_{d-1}+n)\cup\bigl(L_{d-1}+(n+1)\bigr).
\]
The two translates of each losing block interlace to fill one excluded interval.

Now double the third move of $S_2$, replacing $(4,6)$ by $(8,12)$.
The compressed moves $(1,1),(3,2),(8,6)$ decrease $d=x-k$ by
$0,1,2$, respectively. Write $L'_d$ for the new losing indices on
diagonal $d$. For $d\geq2$ the indices with a losing option on an
earlier diagonal form the set
\[
 (L'_{d-1}+2)\cup(L'_{d-2}+6).
\]
The two translates come from different diagonals, so the argument
for a single block no longer applies.

Could a different choice of diagonals restore the recursion?
One move would have to preserve the diagonal index, and the other
two would have to change it by the same nonzero amount. Thus, a
linear form $f$ indexing the diagonals would have to take the
values $0,c,c$ in some order on the three moves, with $c\ne0$.
But $(8,6)=2((1,1)+(3,2))$, so
\[
 f(8,6)=2\bigl(f(1,1)+f(3,2)\bigr).
\]
If $f(8,6)=0$, this gives $0=4c$. Otherwise it gives $c=2c$.
Both force $c=0$. This rules out such a change of coordinates
but leaves the semilinearity question for this game undecided.

\Needspace{8\baselineskip}
\proofpart{Algorithmic consequence of a positive answer}
Even without an analogue of the block construction, a proof that
every such losing set is semilinear would yield an algorithm for
finding a semilinear representation. The reason is that we can
check a proposed representation, as Gurvich and Vyalyi~\cite[\S8]{gv}
observed. By Lemma~\ref{lem:losing-set-criterion}, a semilinear
set $A$ is the losing set precisely when $\mathbb N^2\setminus A=A+S$.
The bases, generators, and moves give Presburger definitions of both
sides, so equality is decidable~\cite[Theorem~1.2]{gs}.

Given $S$, we can therefore enumerate all finite lists of bases
with their generators and test each in turn. If the answer to the
open question is positive, some list represents the losing set.
The search will then terminate, and the list it returns gives a
Presburger formula for that particular $S$.

The formula must be allowed to depend on $S$. Substituting the
moves of $S_n$ into a single formula with the move coordinates
as free variables would define $P_n$ uniformly in $n$. The proof of
Main Theorem~\ref{thm:nonuniform} rules this out even on $y=2x$.

\section*{Declaration on the use of generative AI}
ChatGPT (OpenAI) provided the initial proof ideas for the main results.
It helped revise and polish successive drafts of the manuscript and
produced all the figures and tables.

\mbox{Jiaheng Jin} refined the proofs and wrote the manuscript. In
Section~\ref{sec:criterion}, he distinguished gaps, excluded intervals,
and losing blocks and proposed constructing them recursively from
diagonal~$0$ onward. A separate induction shows that on each such
diagonal the blocks contain exactly the losing indices. He also
proposed a direct test for losing positions using compressed
coordinates. Jin independently verified all the mathematical results
and takes responsibility for the final text and its conclusions.

\bibliographystyle{alphaurl}
\bibliography{PDSG}

\end{document}